\documentclass[journal]{IEEEtran}
\usepackage{amsmath,amssymb}
\usepackage{cite}
 \usepackage{graphicx}
 \usepackage{xcolor}
 \usepackage{eurosym}
\allowdisplaybreaks

\title{Necessary and Sufficient Conditions for Exact Time Series Aggregation with Storage Constraints}
\author{Sonja Wogrin and Luca Santosuosso%
\thanks{The authors are with the Institute of Electricity Economics and Energy Innovation, Graz University of Technology, Graz, Austria.}%
}
\begin{document}
\maketitle

\begin{abstract}
A fundamental challenge of time series aggregation (TSA) in power system optimization is reducing computational complexity without sacrificing accuracy. While exact TSA is established for linear optimization problems with independent time steps, intertemporal storage constraints pose additional challenges.
In this letter, we extend the theoretical foundations of exact TSA to an economic dispatch problem with energy storage. Specifically, we derive and prove necessary and sufficient conditions under which consecutive time steps can be aggregated without changing the optimal objective value, based on constant power-balance and storage-transition dual variables. Identical active constraint sets are not required. Numerical examples illustrate the applicability of these conditions and their potential to reduce temporal resolution without compromising accuracy. Our results provide a theoretical foundation for exact TSA in power system optimization models with storage constraints.
\end{abstract}

\section{Introduction}
\IEEEPARstart{T}{ime} series aggregation (TSA) reduces the computational burden of power system optimization 
by replacing time series with representative periods \cite{teichgraeber2022}. A priori TSA selects these periods 
from input data, such as demand and renewable availability. A posteriori TSA additionally uses model 
outputs, such as costs, dispatch decisions, or dual variables, to guide aggregation \cite{postges2019,sun2019}. Storage 
complicates both approaches through intertemporal coupling: chronology-preserving clustering \cite{pineda2018} and 
seasonal-storage representations \cite{kotzur2018} address this modeling challenge, but do not ensure exactness.

For capacity expansion planning with storage, Li et al.\ \cite{li2022} analyze representative-day optimality gaps 
and their relationship to clustering error. Santosuosso et al.\ \cite{santosuosso2025bounds} establish lower bounds for temporally aggregated mixed-integer linear and quadratic models with time coupling, with performance guarantees from feasible full-model solutions and iterative refinement. These bounds quantify error without characterizing exactness. For independent periods, \cite{wogrin2023} proves exactness under a shared optimal simplex basis, corresponding to identical active constraints in the nondegenerate case. Klatzer et al.\ \cite{klatzer2026} 
provide numerical evidence of effective storage aggregation using active sets and dual information, but a formal theoretical result establishing necessary and sufficient conditions for exact aggregation under storage constraints is still missing.

This letter proves that consecutive-period aggregation in linear economic dispatch with storage is exact if and only if an optimal dual solution has power-balance and storage-transition multipliers that are constant within each group of consecutive time periods to be aggregated (hereafter referred to as a \textit{block}).
Unlike the shared-basis condition \cite{wogrin2023}, different active constraint sets are permitted.

Applying this criterion directly requires optimal full-model dual values, which are generally unavailable before 
solving the original problem. In practice, iterative approaches exploit information from smaller aggregated 
models or submodels to guide aggregation \cite{santosuosso2025bounds,klatzer2026}, with upper and lower bounds 
providing error guarantees \cite{santosuosso2025bounds}. These methods provide a practical route to leveraging our 
theoretical characterization.

\section{Economic Dispatch with Storage: Model Formulation and Optimality Conditions}

% This section presents the full-scale economic dispatch model formulation\footnote{Throughout, uppercase Latin letters denote parameters, lowercase Latin letters denote decision variables, and Greek letters denote dual variables.
% } with intertemporal storage constraints, its KKT optimality conditions, and the aggregated model. 
We now present the full-scale and aggregated economic dispatch model with storage constraints and its KKT conditions.\footnote{Throughout, uppercase Latin letters denote parameters, lowercase Latin letters denote decision variables, and Greek letters denote dual variables.}

\subsection{Full-Scale Model: Economic Dispatch with Storage}
Let $\mathcal{T}=\{0,\ldots,T-1\}$ denote the set of time periods, indexed by
$t$, each of duration $\Delta_t>0$. Let $g\in\mathcal{G}$ index generators,
with generation $p_{g,t}$, variable cost $C_g$, and available capacity
$P_{g,t}$. Energy storage is characterized by charging $p^{\mathrm{c}}_t$, discharging $p^{\mathrm{d}}_t$, and state of charge $s_t$, with charging and discharging capacities
$P^{\mathrm{c}}>0$ and $P^{\mathrm{d}}>0$, energy capacity $S>0$, and efficiencies
$\eta^{\mathrm{c}},\eta^{\mathrm{d}}\in(0,1]$.
The initial state of charge is fixed to $s_0=S^{\mathrm{init}}$, with $0\leq S^{\mathrm{init}}\leq S$. The final state $s_T$ is free but bounded. Let $D_t$ denote demand and $p^{\mathrm{ns}}_t$ non-supplied power, penalized at $C^{\mathrm{ns}}$. The full-scale linear economic dispatch model is
\begin{subequations}\label{eq:full}
\begin{align}
\min\quad &\sum_{t\in\mathcal{T}}\sum_{g\in\mathcal{G}} C_gp_{g,t}\Delta_t
+\sum_{t\in\mathcal{T}} C^{\mathrm{ns}}p^{\mathrm{ns}}_t\Delta_t \label{eq:fullobj}\\
\text{s.t.}\quad &\bigl(D_t-p^{\mathrm{d}}_t+p^{\mathrm{c}}_t-\sum_g p_{g,t}-p^{\mathrm{ns}}_t\bigr)\Delta_t=0, \notag\\
&\hspace{12mm}\forall t\in\mathcal{T}:\ \lambda_t,\label{eq:balance}\\
&s_{t+1}-s_t-\eta^{\mathrm{c}} p^{\mathrm{c}}_t\Delta_t+p^{\mathrm{d}}_t\Delta_t/\eta^{\mathrm{d}}=0, \notag\\
&\hspace{12mm}\forall t\in\mathcal{T} :\ \gamma_{t+1},\label{eq:storage}\\
&0\leq p_{g,t}\leq P_{g,t},\quad \forall g,t\in\mathcal{G}\times\mathcal{T}:\ \underline\mu_{g,t},\overline\mu_{g,t},\label{eq:genbounds}\\
&0\leq p^{\mathrm{c}}_t\leq P^{\mathrm{c}},\quad \forall t\in\mathcal{T}:\ \underline\mu^{\mathrm{c}}_t,\overline\mu^{\mathrm{c}}_t,\label{eq:chargebounds}\\
&0\leq p^{\mathrm{d}}_t\leq P^{\mathrm{d}},\quad \forall t\in\mathcal{T}:\ \underline\mu^{\mathrm{d}}_t,\overline\mu^{\mathrm{d}}_t,\label{eq:dischargebounds}\\
&0\leq s_t\leq S,\quad \forall t\in\mathcal{T} \cup \{T\}:\ \underline\mu^{\mathrm{s}}_t,\overline\mu^{\mathrm{s}}_t,\label{eq:socbounds}\\
&0\leq p^{\mathrm{ns}}_t,\quad \forall t\in\mathcal{T}:\ \underline\mu^{\mathrm{ns}}_t.\label{eq:nsbounds}
%&s_0=S^{\mathrm{init}}:\ \nu.\label{eq:initial}
\end{align}
\end{subequations}
All dual variables $\underline\mu, \overline\mu$ associated with inequalities are nonnegative; equality multipliers are free. We do not consider any cyclic or fixed-terminal SoC condition.

\subsection{KKT Optimality Conditions}

We now derive KKT optimality conditions for the linear problem \eqref{eq:full}. The stationarity conditions for generation, charging, discharging, and non-supplied power are
\begin{subequations}\label{eq:KKT}
\begin{align}
&(C_g-\lambda_t)\Delta_t+\overline\mu_{g,t}
-\underline\mu_{g,t}=0,
\quad \forall g\in\mathcal G,\ t\in\mathcal T,
\label{eq:KKTGen}\\
&(\lambda_t-\eta^{\mathrm{c}}\gamma_{t+1})\Delta_t
+\overline\mu^{\mathrm{c}}_t-\underline\mu^{\mathrm{c}}_t=0,
\quad \forall t\in\mathcal T,
\label{eq:KKTC}\\
&(-\lambda_t+\gamma_{t+1}/\eta^{\mathrm{d}})\Delta_t
+\overline\mu^{\mathrm{d}}_t-\underline\mu^{\mathrm{d}}_t=0,
\quad \forall t\in\mathcal T.
\label{eq:KKTD}\\
&(C^{\mathrm{ns}}-\lambda_t)\Delta_t-\underline\mu^{\mathrm{ns}}_t=0,
\quad \forall t\in\mathcal T.\label{eq:KKTNS}
\end{align}
\end{subequations}

For the intermediate SoC states $s_t$, $t\in\mathcal{T}\setminus\{0\}$,
and the terminal state $s_T$, respectively, stationarity yields:
\begin{subequations}\label{eq:KKTSoCs}
\begin{align}
&\gamma_t-\gamma_{t+1}+\overline\mu_t^{\mathrm{s}}-\underline\mu_t^{\mathrm{s}}=0,
\quad \forall t\in\mathcal{T} \setminus\{0\},\label{eq:KKTSoC}\\
&\gamma_T+\overline\mu_T^{\mathrm{s}}-\underline\mu_T^{\mathrm{s}}=0.\label{eq:KKTTerminal}
\end{align}
\end{subequations}
The fixed initial state $s_0=S^{\mathrm{init}}$ is eliminated when writing stationarity. Primal and dual feasibility and complementary slackness complete the KKT conditions; in particular,
$\overline\mu_{g,t}(P_{g,t}-p_{g,t})=0$ and
$\underline\mu_{g,t}p_{g,t}=0$, with analogous relations for
$p^{\mathrm{c}}_t$, $p^{\mathrm{d}}_t$, $p^{\mathrm{ns}}_t$, and $s_t$.

\subsection{Aggregated Economic Dispatch Model with Storage}
Partition $\mathcal{T}$ into consecutive blocks $B_k$, keeping the first
and last dispatch periods as singletons. Define the block duration
$\Delta_k=\sum_{t\in B_k}\Delta_t$ and duration-weighted input data
\begin{equation}\label{eq:aggdata}
D_k=\frac{\sum_{t\in B_k}\Delta_tD_t}{\Delta_k},\qquad
P_{g,k}=\frac{\sum_{t\in B_k}\Delta_tP_{g,t}}{\Delta_k}.
\end{equation}
The aggregated model retains the structure of \eqref{eq:full}:
one power balance per block, one storage transition from the
SoC at the start to that at the end of each block, and bounds on the
retained SoC states. It uses variables
$p_{g,k}$, $p^{\mathrm{c}}_k$, $p^{\mathrm{d}}_k$, and $p^{\mathrm{ns}}_k$ while parameters $P^{\mathrm{c}}$, $P^{\mathrm{d}}$, $S$, $\eta^{\mathrm{c}}$, $\eta^{\mathrm{d}}$ remain unchanged.
In particular, the transition for a block $B_k=\{a,\ldots,b\}$ is
\begin{equation}\label{eq:aggstorage}
s_{b+1}-s_a-\eta^{\mathrm{c}} p^{\mathrm{c}}_k\Delta_k
+p^{\mathrm{d}}_k\Delta_k/\eta^{\mathrm{d}}=0.
\end{equation}
The initial condition $s_0=S^{\mathrm{init}}$ remains fixed;
the terminal state $s_T$ remains free but bounded.

%-----------------------------------------------------
\section{Necessary and Sufficient Conditions for Exactness}
\label{sec:SufficientConditions}

Theorem~\ref{thm:main} provides necessary and sufficient conditions for exact aggregation of two consecutive time periods, so the aggregated and full-scale models have the same optimal objective value. Corollary~\ref{cor:blocks} extends this to consecutive blocks.

% We first present Theorem 1, then we discuss the repercussions of this result and how to leverage these theoretical findings to solve real-life power system models.

\newtheorem{theorem}{Theorem}
\newtheorem{corollary}{Corollary}
\begin{theorem}\label{thm:main}
Assume model \eqref{eq:full} is feasible and admits a primal--dual optimum. Consider two adjacent, nonboundary periods $t,t+1\in\mathcal{T}$ to be replaced by a single period $k$. The aggregated LP has the same optimal objective value as the full LP if and only if there exists an optimal dual solution of the full model satisfying
\begin{equation}\label{eq:condition}
\lambda_t=\lambda_{t+1},\qquad \gamma_{t+1}=\gamma_{t+2}.
\end{equation}
\end{theorem}

\begin{IEEEproof}
    \textbf{Sufficiency.} 
Let $x\in\{p,p^{\mathrm{c}},p^{\mathrm{d}},p^{\mathrm{ns}}\}$ denote a power-variable, with the construction applied to each generator $g$ when $x=p$. If \eqref{eq:condition} holds, an optimal aggregated solution is obtained by duration-weighted averaging of the original optimal $x_t$ over the two periods and retaining $s_t$ and $s_{t+2}$.
%Identical active bound sets are not required.

Take an optimal full-model primal--dual solution satisfying \eqref{eq:condition}. For each power variable $x$, define
\begin{equation}\label{eq:sufficiencyAverage}
x_k=\frac{\Delta_t x_t+\Delta_{t+1}x_{t+1}}{\Delta_k},
\qquad \Delta_k=\Delta_t+\Delta_{t+1},
\end{equation}
and retain $s_t,s_{t+2}$. Summing the original balance and storage equations establishes the aggregated equalities. Duration-weighted averaging preserves power bounds using \eqref{eq:aggdata}, and retained SoC bounds remain satisfied. Since cost parameters are time-independent, the objective value is unchanged.

Set $\lambda_k=\lambda_t=\lambda_{t+1}$ and $\gamma_{k+1}=\gamma_{t+1}=\gamma_{t+2}$. Define the common stationarity coefficient $r^x$, coming from \eqref{eq:KKT}, as
\begin{align}\label{eq:sufficiencyCoefficients}
r^{p}&=C_g-\lambda_k,\qquad
r^{p^{\mathrm{c}}}=\lambda_k-\eta^{\mathrm{c}}\gamma_{k+1},\notag\\
r^{p^{\mathrm{d}}}&=-\lambda_k+\gamma_{k+1}/\eta^{\mathrm{d}},\qquad
r^{p^{\mathrm{ns}}}=C^{\mathrm{ns}}-\lambda_k\geq 0.
\end{align}
For each power variable, choose aggregated bound multipliers
\begin{equation}\label{eq:sufficiencyBoundMultipliers}
\underline\mu^{x}_{k}=\Delta_k\max\{r^{x},0\},\quad
\overline\mu^{x}_{k}=\Delta_k\max\{-r^{x},0\},
\end{equation}
The upper-bound formula applies only where an upper bound exists. These multipliers are nonnegative and satisfy stationarity. If $r^{x}>0$, original stationarity and complementary slackness force both original variables to their lower bounds; if $r^{x}<0$, both attain their upper bounds. Their averages therefore attain the corresponding aggregated bounds. If $r^{x}=0$, all applicable bound multipliers vanish. Thus, complementary slackness holds in every case.

By \eqref{eq:KKTSoC} and \eqref{eq:condition}, the eliminated state $s_{t+1}$ has equal bound multipliers $\underline\mu^{\mathrm{s}}_{t+1}=\overline\mu^{\mathrm{s}}_{t+1}$. Since $S>0$, at least one bound is slack, so both multipliers vanish by complementary slackness. Retain the other SoC values and their bound multipliers. The common transition multiplier preserves stationarity at the retained states, and complementary slackness still holds there. All remaining variables and multipliers are unchanged.

The constructed primal--dual pair satisfies the aggregated KKT conditions and is therefore optimal. Since its objective equals the full-model optimum, aggregation is exact.

\textbf{Necessity.} Assume the full and aggregated LPs have the same finite optimal value. Take an optimal aggregated dual solution and lift it to the full model by setting
\begin{equation}\label{eq:necessityDualLift}
\lambda_t=\lambda_{t+1}=\lambda_k,\qquad
\gamma_{t+1}=\gamma_{t+2}=\gamma_{k+1}.
\end{equation}
For each power-variable type $x$ and $j\in\{t,t+1\}$, set
\begin{equation}\label{eq:necessityPowerBounds}
\underline\mu^{x}_{j}=\frac{\Delta_j}{\Delta_k}\underline\mu^{x}_{k},\qquad
\overline\mu^{x}_{j}=\frac{\Delta_j}{\Delta_k}\overline\mu^{x}_{k}.
\end{equation}
% Set $\underline\mu^{\mathrm{s}}_{t+1}=\overline\mu^{\mathrm{s}}_{t+1}=0$ and copy all remaining multipliers unchanged.
Set $\underline\mu^{\mathrm{s}}_{t+1}=\overline\mu^{\mathrm{s}}_{t+1}=0$, leaving other multipliers unchanged.

Each original power-variable stationarity equation is its aggregated counterpart scaled by $\Delta_j/\Delta_k$. Equal transition multipliers ensure stationarity at the removed SoC state; retained-state stationarity is unchanged. All bound multipliers are nonnegative, establishing dual feasibility.

By \eqref{eq:aggdata}, summing over $j\in\{t,t+1\}$ gives
\begin{equation}\label{eq:necessityObjectivePreservation}
\sum_j\lambda_jD_j\Delta_j=\lambda_kD_k\Delta_k,\quad
\sum_j\overline\mu_{g,j}P_{g,j}=\overline\mu_{g,k}P_{g,k}.
\end{equation}
Constant charging and discharging capacities, zero lower bounds on non-supplied power, and the retained-state multipliers preserve the remaining dual-objective terms. Thus, the lifted dual value equals the aggregated optimum and, by the assumed exactness, the full optimum. The lifted solution is optimal and satisfies \eqref{eq:condition}.
\end{IEEEproof}

\begin{corollary}\label{cor:blocks}
Under Theorem~\ref{thm:main}'s assumptions, a consecutive-block partition with singleton first and last periods is exact if and only if one optimal full-model dual solution has constant $\lambda_t$ and $\gamma_{t+1}$ within each block.
\end{corollary}
\begin{IEEEproof}
Apply Theorem~\ref{thm:main} successively within each block for sufficiency, preserving common dual values. For necessity, its dual lifting construction applied in reverse preserves feasibility and objective value, yielding an optimal full-model dual solution constant within each block.
\end{IEEEproof}

%------------------------------
\section{Numerical Case Studies}
\label{sec:CaseStudies}

\begin{figure}[t]
    \centering
    \includegraphics[width=0.48\textwidth]{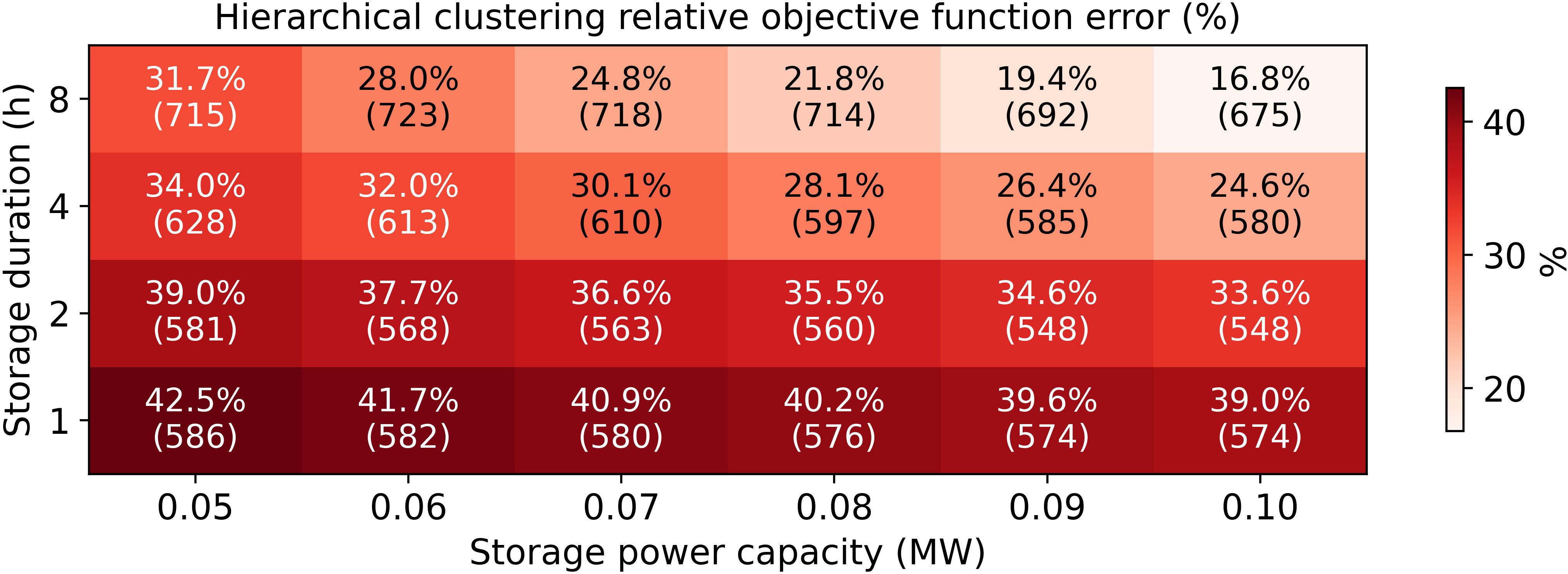}
    \caption{
    Relative objective function error of chronological hierarchical clustering with respect to the full-scale model for varying storage power capacities and energy-to-power ratios.
    Parentheses show the number of blocks obtained by dual-based aggregation for each configuration.
    }
    \label{fig:hierarchical_error_heatmap_v2}
\end{figure}

\begin{figure}[t]
    \centering
    \includegraphics[width=0.485\textwidth]{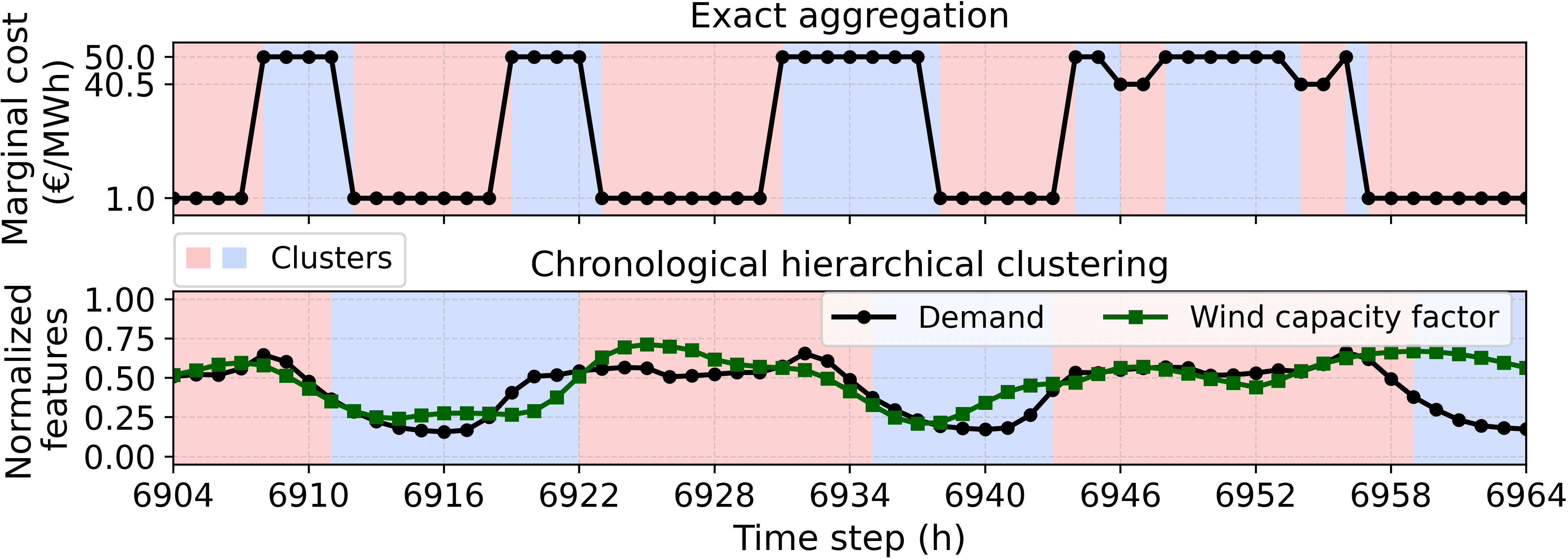}
    \caption{
    Comparison of exact aggregation (top) and chronological hierarchical clustering (bottom) over a selected time window. Shaded regions indicate consecutive blocks, while the curves show the full-scale marginal costs (top) and the normalized demand and wind capacity factor (bottom).
    }
    \label{fig:marginal_cost_vs_hierarchical_clusters_zoom}
\end{figure}

We use the demand and wind capacity factor time series from \cite{wogrin2023}, covering $|\mathcal{T}|=8736$ hourly periods ($\Delta_t=1$ h). Demand is normalized to $[0,1]$. The system comprises one thermal generator with a capacity of $0.6$ MW and an operating cost of $50$ \euro/MWh, and one wind generator with an installed capacity of $1.0$ MW and an operating cost of $1$ \euro/MWh. Wind availability in each hour is determined by the capacity factor. Non-supplied energy is penalized at $10000$ \euro/MWh. The storage unit starts empty ($s_0=0$) and has charging and discharging efficiencies of $0.9$ and equal power limits $P^{\mathrm{c}}=P^{\mathrm{d}}$. Its energy capacity is $S=P^{\mathrm{c}}\rho$, where $\rho$ is the energy-to-power ratio in hours.

% Fig.~\ref{fig:hierarchical_error_heatmap_v2} shows how the aggregation error varies with storage power capacity and the energy-to-power ratio. Fig.~\ref{fig:marginal_cost_vs_hierarchical_clusters_zoom} shows the marginal costs and resulting clusters for $P^{\mathrm{c}}=P^{\mathrm{d}}=0.05$ MW and $\rho=1$ h, giving an energy capacity of $S=0.05$ MWh.

Fig.~\ref{fig:hierarchical_error_heatmap_v2} shows how the relative objective error of chronological hierarchical clustering \cite{pineda2018} varies with storage power capacity and the energy-to-power ratio $\rho$, which ranges from 1 to 8 h. At matched block counts (548--723), hierarchical clustering yields relative objective errors of 16.8--42.5\%, while aggregation based on $\lambda$ and $\gamma$ preserves the full-scale optimal objective value in all 24 configurations. The hierarchical clustering error stems mainly from misrepresenting non-supplied energy. Across the tested grid, the error decreases as either storage power capacity or duration increases.

Fig.~\ref{fig:marginal_cost_vs_hierarchical_clusters_zoom} compares the block boundaries over a selected time window for $P^{\mathrm{c}}=P^{\mathrm{d}}=0.05$ MW and $\rho=1$ h, giving $S=0.05$ MWh. The top panel shows the exact blocks alongside the marginal cost $\lambda$. Every change in $\gamma$ coincides with a change in $\lambda$ in this case, so plotting the marginal cost suffices to show the exact block boundaries. The bottom panel shows how hierarchical clustering uses demand and wind availability to produce boundaries that differ from those of exact aggregation.

% \textcolor{blue}{
% For the sensitivity analyses in Figs.~\ref{fig:hierarchical_error_heatmap_v2},
% the storage power capacity and energy-to-power ratio are varied across the considered parameter ranges.
% For Fig.~\ref{fig:marginal_cost_vs_hierarchical_clusters_zoom},
% we set $P^{\mathrm{c}}=P^{\mathrm{d}}=0.05$ MW and $\rho=1$ h,
% corresponding to an energy capacity of $S=0.05$ MWh.
% The demand and wind capacity factor time series are taken from \cite{wogrin2023},
% with demand normalized to the interval $[0,1]$.

%------------------------------------------------------------
\section{Conclusion}
This letter establishes necessary and sufficient dual conditions for exact time series aggregation in linear economic dispatch with storage: there exists an optimal full-model dual solution with constant power-balance and storage-transition multipliers within each block.  
This result extends the earlier basis-oriented approach in \cite{wogrin2023} by allowing exact aggregation without requiring identical active constraint sets and by incorporating intertemporal storage constraints.
Numerical examples illustrate these conditions, achieving exact optimization results while reducing the number of periods by up to 93.7\% (from 8736 original time periods to 548 aggregated blocks). This provides a theoretical foundation for dual-informed TSA and a precise target for practical aggregation methods.

% IEEE PES Author's Kit requests disclosure of AI-generated writing and
% citation to the AI system in sections concerned. Confirm exact wording
% and applicability before submission; add an acknowledgment as required.
% \section*{Acknowledgment}
% [PLACEHOLDER --- Check current IEEE AI-generated-text disclosure rules.]

\end{document}